\documentclass[11pt,reqno,a4paper]{amsart}
\usepackage[T1]{fontenc}
\usepackage{lmodern,amsmath,amssymb,mathtools}
\usepackage[expansion=false]{microtype}
\usepackage[a4paper,textwidth=151mm,textheight=232mm,headheight=14pt,headsep=7mm,centering]{geometry}
\usepackage{xcolor}
\definecolor{linkblue}{RGB}{22,68,100}
\usepackage[unicode,bookmarksnumbered,colorlinks,linkcolor=linkblue,
  citecolor=linkblue,urlcolor=linkblue,pdfauthor={},
  pdftitle={Asymptotic stability of higher-order kernel bundles on curves}]{hyperref}
\usepackage[capitalize,noabbrev]{cleveref}
\allowdisplaybreaks[1]
\newtheorem{mainthm}{Theorem}

\crefname{mainthm}{Theorem}{Theorems}
\newtheorem{theorem}{Theorem}[section]
\newtheorem{conjecture}[theorem]{Conjecture}
\crefname{conjecture}{Conjecture}{Conjectures}
\newtheorem{lemma}[theorem]{Lemma}
\newtheorem{proposition}[theorem]{Proposition}
\newtheorem{corollary}[theorem]{Corollary}
\theoremstyle{remark}
\newtheorem{remark}[theorem]{Remark}
\numberwithin{equation}{section}
\DeclareMathOperator{\rk}{rk}
\DeclareMathOperator{\ch}{ch}
\DeclareMathOperator{\Pic}{Pic}
\DeclareMathOperator{\Sym}{Sym}
\DeclareMathOperator{\Coh}{Coh}
\DeclareMathOperator{\Ext}{Ext}
\DeclareMathOperator{\coker}{coker}
\DeclareMathOperator{\id}{id}
\newcommand{\OO}{\mathcal O}
\newcommand{\PP}{\mathcal P}
\newcommand{\CC}{\mathbb C}

\newcommand{\QQ}{\mathbb Q}
\newcommand{\pP}{\mathbb P}
\newcommand{\ii}{\mathrm i}
\newcommand{\kfield}{\mathbf{k}}
\newcommand{\arx}[1]{\href{https://arxiv.org/abs/#1}{arXiv:#1}}
\newcommand{\doi}[2]{\href{https://doi.org/#1}{#2}}
\title[Higher-order kernel bundles on curves]{Asymptotic stability of higher-order\\ kernel bundles on curves}
\author{Rong Du}
\address{Department of Mathematics, East China Normal University, Shanghai, 200241, P.\ R.\ China}
\email{rdu@math.ecnu.edu.cn}

\author{Hao Max Sun}
\address{Department of Mathematics, Shanghai Normal University, Shanghai, 200234, P.\ R.\ China}
\email{hsun@shnu.edu.cn}

\date{}
\makeatletter
\@ifundefined{subjclassname@2020}{%
  \@namedef{subjclassname@2020}{\textup{2020} Mathematics Subject Classification}}{}
\makeatother
\begin{document}
\begin{abstract}
Let $C$ be a smooth projective curve of genus $g\ge 2$ in characteristic
zero and let $L$ be a line bundle on $C$. Put $A=g(k+1)^2$ and
$r=\deg L-g-k$. We prove that the kernel of evaluation of $k$-jets of
$L$ is stable if $r\ge A(A+1)$. This gives a uniform bound in the
semistability conjecture of Ein and Lazarsfeld. As a corollary, we
answer a question of Coskun, Larson and Vogt. For every such curve
$C$, the normal bundle of its $n$-canonical embedding is stable whenever
$2n(g-1)\ge 16g^2+5g+1$. We pull a Picard bundle
back to a symmetric product and restrict it along the flag obtained by
adding a fixed point. The restriction argument uses the integrality of
twice the second Chern character against the polarization. In genus two
we prove stability for $r>A$ by a Fourier--Mukai argument on the Jacobian.
Finally, a family of auxiliary bundles gives semistability when $A$
divides $r$ and stability at every such rank greater than $A$.
\end{abstract}
\maketitle

\section{Introduction}\label{sec:introduction}

Let $C$ be a smooth connected projective curve of genus $g$ over an
algebraically closed field of characteristic zero, and let $L$ be a
line bundle of degree $d$ on $C$. Write $p_1,p_2:C\times C\to C$
for the projections and $\mathcal I_\Delta$ for the ideal of the
diagonal. For $k\ge0$, the \emph{bundle of principal parts of order $k$}
of $L$ is
\[
 P^k(L):=p_{2*}\!\left(p_1^*L\otimes\OO_{(k+1)\Delta}\right),
 \qquad\text{where}\qquad
 \OO_{(k+1)\Delta}=\OO_{C\times C}/\mathcal I_\Delta^{k+1}.
\]
It has rank $k+1$. Its fiber at $x\in C$ is
$H^0((k+1)x,L|_{(k+1)x})$, the space of $k$-jets of $L$ at $x$.
The evaluation map restricts a section to the subscheme $(k+1)x$.
For $d\ge 2g+k$, this gives the short exact sequence
\cite[(3.0.1)]{EN}
\begin{equation}\label{eq:jets}
 0\longrightarrow R^k(L)\longrightarrow H^0(C,L)\otimes\OO_C
 \xrightarrow{\ \mathrm{ev}^k_L\ } P^k(L)\longrightarrow 0 .
\end{equation}

If the complete linear system $|L|$ embeds $C$ in $\pP=\pP(H^0(C,L)^\vee)$,
the Euler and conormal sequences identify the first two cases with
\[
 R^0(L)^\vee\otimes L\simeq T_{\pP}|_C,\qquad
 R^1(L)^\vee\otimes L\simeq N_{C/\pP}.
\]
The higher kernels likewise record the osculating spaces of the
embedding. In \cite{EL} Ein and Lazarsfeld proposed the following conjecture:
\begin{conjecture}\label{conj:EL}
For every pair of integers $g,k\ge0$ there exists an integer $d(g,k)$
such that $R^k(L)$ is slope semistable for every smooth connected
projective curve $C$ of genus $g$ over an algebraically closed field
of characteristic zero and every line bundle $L$ on $C$ of degree
$d\ge d(g,k)$.
\end{conjecture}
The main aim of this paper is to prove this conjecture.

\subsection{Results}
Throughout the paper stability of sheaves means slope stability unless a
stability condition is specified, and we use the notation
\begin{equation}\label{eq:notation}
 m=k+1,\qquad r=d-g-k,\qquad A=gm^2 .
\end{equation}
The filtration of $P^k(L)$ with graded pieces $L\otimes\omega_C^i$,
$0\le i<m$, gives
\begin{equation}\label{eq:invariants}
 \rk R^k(L)=r,\qquad \deg R^k(L)=-mr-A,\qquad
 \mu(R^k(L))=-m-\frac{A}{r}.
\end{equation}
Thus the distance from the slope to its limiting value is exactly $A/r$.

\begin{mainthm}\label{thm:main}
Let $g\ge2$. For every $C$ and $L$ as above, $R^k(L)$ is stable if
\[
                  r\ge A(A+1).
\]
\end{mainthm}

In particular one may take $d(g,k)=g+k+g(k+1)^2(g(k+1)^2+1)$
for $g\ge2$. On $\pP^1$ one has
$R^k(L)\simeq\OO_{\pP^1}(-m)^{\oplus(d-m+1)}$ for $d\ge m$,
as follows from the bidegree of the diagonal. On an elliptic curve
Ein and Lazarsfeld proved polystability for $d\ge k+2$
\cite[Theorem~4.1]{EL}. These statements together with
\cref{thm:main} prove \cref{conj:EL} in all genera.
For example, when $k=1$ the theorem gives stability of the normal
bundle of every complete embedding of degree at least
$16g^2+5g+1$ for $g\ge2$.

In genus two, the Abel--Jacobi embedding realizes $C$ as a theta divisor
on its Jacobian. This allows us to obtain a sharper bound.

\begin{mainthm}\label{thm:two}
Let $g=2$. Then $R^k(L)$ is semistable for $r\ge 2m^2$ and stable
for $r>2m^2$.
\end{mainthm}

When $r=2m^2$, the semistability of $R^k(L)$ follows from Ein and Niu
\cite[Corollary~1.4]{EN} for $k\ge1$ and from Ein and Lazarsfeld
\cite[Proposition~3.2]{EL} for $k=0$. For $r>2m^2$, \cref{thm:two}
gives stability even when the rank and degree are not coprime.
For instance, when $k=2$ and $d=24$, the bundle has rank $20$ and degree $-78$.

\subsection{Evaluation kernels and normal bundles}
In \eqref{eq:jets}, $P^0(L)\simeq L$ and the kernel $R^0(L)$ is denoted by $M_L$.
For the canonical linear system of a nonhyperelliptic curve, Paranjape and
Ramanan proved stability of $M_{\omega_C}$ \cite{PR}.
Ein and Lazarsfeld proved cohomological semistability for $d\ge2g$
and cohomological stability for $d\ge2g+1$ \cite[Proposition~3.2]{EL}.
Butler studied kernels of evaluation for vector bundles in connection
with normal generation \cite{But}. For a generating subspace of
$H^0(C,L)$ the choice of subspace also matters. Bhosle, Brambila-Paz
and Newstead treated Butler's conjecture for general linear systems
\cite{BBN}. Mistretta and Stoppino related the stability of the dual
span to linear stability and the Clifford index \cite{MS}. Farkas
and Larson proved the strong form of Butler's conjecture for general
curves of genus at least three in their work on minimal resolutions
\cite{FL}. For analogous questions about evaluation kernels on surfaces
and abelian varieties see \cite{ELM,CL}. In particular,
\cite[Remark~1.4]{CL} discusses higher-order kernels.

For $k=1$ the quantifiers in the conjecture have a geometric consequence.
As the degree increases with $g$ fixed, the ambient dimension of a
complete nonspecial linear system is $d-g$. This differs from the problem of
varying the degree in a fixed projective space. For general
Brill--Noether curves, Coskun, Larson and Vogt studied normal bundles
in $\pP^3$ \cite{CLVspace}, and Coskun, Jovinelly and Larson treated
$\pP^4$ \cite{CJL}. Coskun and Smith obtained stability bounds in
arbitrary fixed ambient dimension \cite{CS}. For general canonical
curves of genus at least seven, semistability was proved in
\cite{CLVcan}. We refer to \cite{CLVsurvey} for a survey of these
questions. For complete linear systems, Liu
\cite[Theorem~2.1]{Liu} proves that on a fixed hyperelliptic curve of
genus $g\ge2$, the complete embedding given by a general line bundle
of degree $n+g$, $n\ge3$, has semistable normal bundle precisely when
$n\ge3g+1$. The bounds here apply also to special choices of the line
bundle within its Picard variety.

One consequence concerns the last question of Coskun, Larson and
Vogt in \cite[Problem~5.19]{CLVsurvey}. In characteristic zero we
obtain a uniform answer to the eventual stability question. The
classification of the unstable locus in smaller degrees is separate.

\begin{corollary}\label{cor:pluri}
Let $C$ be any smooth curve of genus $g\ge2$. The normal bundle of
the complete $n$-canonical embedding is stable whenever
\[
                   2n(g-1)\ge 16g^2+5g+1 .
\]
\end{corollary}
\begin{proof}
Apply \cref{thm:main} with $k=1$ and $L=\omega_C^{\otimes n}$.
The bound ensures very ampleness, and dualization and twisting by
$L$ preserve stability.
\end{proof}

\subsection{Interpolation and the critical degree}
A nonspecial bundle $F$ satisfies interpolation if, for every $s\ge0$,
evaluation of global sections at $s$ general points has maximal rank.
For their sum $D$, this means that $H^0(F(-D))=0$ or $H^1(F(-D))=0$.
See Atanasov \cite{Ata}
for the relation to stability, Larson \cite{Lar} for restricted tangent
bundles, and Atanasov, Larson and Yang \cite{ALY} and Larson and Vogt
\cite{LV} for normal bundles.

For a very ample $L$, Ein and Niu \cite[Theorem~1.2]{EN} proved
interpolation for $F=R^k(L)^\vee\otimes L$ whenever $r\ge A$.
Riemann--Roch gives
\[
             \frac{\chi(F)}{r}=d-g+k+2+\frac{A}{r}.
\]
At $r=A$ this is an integer. Taking $s=\chi(F)/r$ gives a twist
with both cohomology groups zero. A destabilizing subbundle would
have positive Euler characteristic after the same twist, which is
impossible. This is the semistability result of
\cite[Corollary~1.4]{EN}. For $r>A$ the displayed number lies strictly
between consecutive integers, so a twist by a divisor cannot give
the same argument. In \cref{sec:test} we replace the line bundle used
to test cohomology by a vector bundle. Its rank is chosen to clear
the denominator of the slope.

\begin{mainthm}\label{thm:progression}
Let $g\ge2$ and $r=\ell A$ for an integer $\ell\ge1$.
Then $R^k(L)$ is semistable. It is stable if $\ell\ge2$.
\end{mainthm}

For $2\le\ell\le A$ this gives degrees below the uniform bound in
\cref{thm:main}. For example, in genus three and order two the first
such rank is $54$, corresponding to degree $59$. The three theorems
give sufficient conditions. We do not obtain the entire range $r>A$
for higher genera.

A different asymptotic question arises in work of Fulger and Murayama
\cite{FM}. They relate nefness on $C\times C$ to the limiting minimal
slopes of higher conormal bundles with order and degree growing
together. Here the order is fixed, and we obtain stability for each
degree beyond a uniform bound. The estimate of \cref{thm:main} does
not imply the nefness statement in that regime.

\subsection{The proofs}
The Picard bundle on a Jacobian is the direct image of a normalized
Poincar\'e bundle. Its geometry is closely related to the symmetric
products of the curve \cite{MatP,MatS,ACGH,BKLV}. Kempf proved
stability in rank $g$ \cite{Kem}, and Ein and Lazarsfeld established
it in higher rank \cite{EL}. Their elliptic-curve argument realizes
$R^k(L)$ up to a twist as an isogeny pullback of a Picard bundle.
In higher genus the same construction includes a restriction to the
Abel curve. Stability on the Jacobian alone gives no immediate control
of this restriction.

We factor this last step through the flag
\[
 C=C^{(1)}\subset C^{(2)}\subset\cdots\subset C^{(2g)}
\]
obtained by adding a point. At the top a determinant calculation
proves stability with respect to the class of $C^{(2g-1)}$.
At every subsequent step the polarization has top self-intersection
one, and the pulled-back bundle has the same three numerical
invariants. This allows one restriction theorem to apply repeatedly.

The restriction theorems of Mehta and Ramanathan \cite{MR1,MR2}
and Flenner \cite{Fle} concern general members of sufficiently
positive systems. For our fixed divisors the relevant approach is
to bound the discriminant of an elementary transform, as in the
effective restriction theory of Bogomolov and Langer
\cite{Bog,Lan04}. See also \cite[Chapter~7]{HL}. For the converse
implication from stability on a fixed smooth ample divisor to
stability on the ambient variety, see \cite[Theorem~3.1]{Mis}.
In \cref{sec:restr} we exploit
the integrality of two Chern numbers near the endpoints of the
allowed interval of slopes. This yields a criterion for a prescribed
divisor even when its linear system has no moving part.
Sections~\ref{sec:jac} and~\ref{sec:sym} apply it to the Abel curve.

In genus two the Abel curve is a theta divisor. The proof in
\cref{sec:surface} uses Mukai's equivalence \cite{Muk}, Bridgeland's
description of stability conditions on abelian surfaces \cite{Bri},
and the equal-phase restriction argument of Feyzbakhsh \cite{Fey}.
The Fourier--Mukai transform turns the two required stability tests
into estimates for a sheaf supported on a curve. Finally,
\cref{sec:test} gives a separate proof of \cref{thm:progression}.
The auxiliary bundles there have the smallest rank allowed by the
Euler characteristic. Varying an extension class makes it possible
to detect strict stability by factoring a determinant.

\subsection*{Acknowledgments}
%The author is grateful to the referee for his or her valuable
%comments and pointing out some errors in the earlier version of this paper.
%Special thanks are due to the referee for the suggestion for
The first author was sponsored by National Natural Science Foundation of China (Grant No. 12471040) and Science and Technology Commission of Shanghai Municipality (Grant No. 22DZ2229014). The second author was supported by National Natural Science Foundation of China (Grant No. 12371047, 11771294) and Natural Science Foundation of Shanghai (Grant No. 23ZR1447000).

\medskip
\noindent\textbf{AI declaration.}
The authors proposed the research questions and ideas of this paper. This work was partially assisted by AI. AI tools also assisted with English editing and checking the exposition. The authors are responsible for the final mathematical content.

\section{Restriction to a divisor of degree one}\label{sec:restr}

Let $X$ be a smooth projective variety of dimension $n\ge2$ over
an algebraically closed field of characteristic zero. Let $H$ be
an ample Cartier divisor with $H^n=1$. For a coherent
sheaf $F$ on $X$ write
\[
 c(F)=c_1(F)\cdot H^{n-1},\qquad
 s(F)=2\ch_2(F)\cdot H^{n-2}.
\]
Both numbers are additive in exact sequences. They are integers
because $2\ch_2=c_1^2-2c_2$. We use $\mu_H(F)=c(F)/\rk F$ for
positive-rank sheaves.

\begin{theorem}\label{thm:rest}
Let $Y\subset X$ be a smooth integral divisor numerically equivalent
to $H$. Let $E$ be an $H$-semistable vector bundle satisfying
\[
 \rk E=r,\qquad c(E)=-A,\qquad s(E)=0,\qquad
 A\ge2,\qquad r\ge A(A+1).
\]
Then $E|_Y$ is $H|_Y$-semistable. If $E$ is $H$-stable, then
$E|_Y$ is $H|_Y$-stable.
\end{theorem}

For every $H$-semistable torsion-free sheaf $G$ of rank $u$ we have
\begin{equation}\label{eq:bg}
 s(G)\le \frac{c_1(G)^2\cdot H^{n-2}}{u}
              \le \frac{c(G)^2}{u} .
\end{equation}
The first inequality is Bogomolov's inequality in characteristic
zero \cite[Theorem~3.13]{Lan22}, and the second is the Hodge index
theorem with $H^n=1$. We will apply \eqref{eq:bg} both to $G$
and to $G(H)$.

\begin{lemma}\label{lem:integer}
Put $q=A/r$, where $A$ and $r$ satisfy the bounds in
\cref{thm:rest}. Define
\[
 w(F)=-s(F)-(1+2q)\bigl(c(F)+q\rk F\bigr).
\]
Suppose $G$ is $H$-semistable and torsion-free, $1\le u=\rk G\le r$,
and $\mu_H(G)=-q-y$ with $0\le y\le1$. Then $w(G)\ge0$, with
strict inequality if $0<y<1$.
\end{lemma}

\begin{proof}
Since $s(G(H))=s(G)+2c(G)+u$, there are two expressions for $w(G)$,
\begin{equation}\label{eq:weights}
 \begin{aligned}
 w(G)&=-s(G)+(1+2q)uy\\
     &=-s(G(H))+(1-2q)u(1-y).
 \end{aligned}
\end{equation}
Both coefficients $1\pm2q$ are positive. By \eqref{eq:bg},
\begin{equation}\label{eq:parabola}
 \frac{w(G)}{u}\ge -(q+y)^2+(1+2q)y=y(1-y)-q^2 .
\end{equation}
Suppose $w(G)\le0$ and set $\delta=\min\{y,1-y\}$. Then
\[
 \delta(1-\delta)\le\frac{A^2}{r^2}<\frac{r-1}{r^2},
\]
since $r\ge A^2+A$ and $A\ge2$. Monotonicity on $[0,1/2]$
gives $\delta<1/r$.

Take $G'=G$ if $y\le1/2$ and $G'=G(H)$ otherwise. In either case
\[
 \frac{|c(G')|}{u}\le q+\delta<\frac{A+1}{r}.
\]
As $u\le r$, the integer $|c(G')|$ is at most $A$. Consequently
\[
 s(G')\le \frac{c(G')^2}{u}
     \le A\,\frac{|c(G')|}{u}<\frac{A(A+1)}{r}\le1.
\]
The integer $s(G')$ is therefore nonpositive. Inserting this in the
corresponding line of \eqref{eq:weights} gives $w(G)\ge0$, and
equality forces $y=0$ or $y=1$.
\end{proof}

\begin{proof}[Proof of \cref{thm:rest}]
Let $i:Y\hookrightarrow X$ be the inclusion. Take a torsion-free
quotient $E|_Y\twoheadrightarrow Q$ of rank $0<h<r$, and set
$t=c_1(Q)\cdot(H|_Y)^{n-2}$. Form the elementary transform
\[
 0\longrightarrow K\longrightarrow E\longrightarrow i_*Q
 \longrightarrow0 .
\]
Grothendieck--Riemann--Roch for the closed immersion gives
\[
 \ch_1(i_*Q)=h[Y],\qquad
 \ch_2(i_*Q)=i_*\bigl(c_1(Q)-\tfrac h2 c_1(\OO_Y(Y))\bigr).
\]
Thus $c(K)=-A-h$ and $s(K)=h-2t$. The choice of $w$ now gives
\begin{equation}\label{eq:Qweight}
               w(K)=2(t+qh).
\end{equation}

We check the slopes of the Harder--Narasimhan factors
$G_1,\dots,G_p$ of $K$, in decreasing order. The inclusions
$E(-Y)\subset K\subset E$ give
\[
       -q-1\le\mu_H(G_p)\le\mu_H(G_1)\le -q .
\]
Indeed $G_1$ is a subsheaf of $E$. The image $I$ of
$E(-Y)\to G_p$ is a torsion-free quotient of $E(-Y)$ of full rank
in $G_p$, since $E(-Y)$ and $K$ agree off $Y$. Hence
$\mu_H(G_p)\ge\mu_H(I)\ge-q-1$. If $E$ is stable and $p>1$,
both outside inequalities are strict since $\rk G_1,\rk G_p<r$.
For $p=1$ the slope equals $-q-h/r$ and is strictly interior.

By \cref{lem:integer}, $w(K)=\sum_j w(G_j)\ge0$, strictly if $E$
is stable. By \eqref{eq:Qweight}, $t/h\ge-q=\mu_{H|_Y}(E|_Y)$,
again strictly in the stable case. The quotient criterion proves
the assertion.
\end{proof}

\begin{remark}
The estimate \eqref{eq:parabola} alone leaves two intervals near $0$
and $1$ where a negative contribution could occur. Twisting near
the second endpoint makes the \emph{absolute} first Chern number
small in both intervals. The second use of integrality then
rules out a positive value of $s$ even at $r=A(A+1)$.
\end{remark}

\section{Picard bundles and the Abel curve}\label{sec:jac}

Fix $p_0\in C$, let $J=\Pic^0(C)$, and let $j:C\hookrightarrow J$
be the map $x\mapsto\OO_C(x-p_0)$. Write $\theta$ for the canonical
principal polarization. We assume $g\ge2$ from now on. We use
numerical equivalence for Chern classes and cycle classes. The
Poincar\'e formula gives
\begin{equation}\label{eq:class}
        [j(C)]=\frac{\theta^{g-1}}{(g-1)!},\qquad
                 \theta\cdot[j(C)]=g .
\end{equation}
In particular, we may test $\theta$-stability on $J$ using the
rescaled slope $\mu_j(U)=c_1(U)\cdot[j(C)]/\rk U$.

Let $\PP$ be the Poincar\'e bundle on $C\times J$ normalized along
$\{p_0\}\times J$. For a line bundle $M$ of degree $e\ge2g-1$
define
\[
 W_M=(p_J)_*(p_C^*M\otimes\PP),
\]
where the subscripts indicate the two projections. There is no higher
direct image. The standard Picard bundle formulas are
\begin{equation}\label{eq:pic}
 \rk W_M=e-g+1,\qquad c_1(W_M)=-\theta,\qquad \ch_2(W_M)=0 .
\end{equation}
Indeed $c_i(W_M^\vee)=\theta^i/i!$ for $i=1,2$. See
\cite{MatS} and \cite[\S\S2.2--2.3]{BKLV} for these formulas
and \eqref{eq:class}. The bundle $W_M$ is $\theta$-stable by
\cite{Kem} for $e=2g-1$ and by \cite{EL} for $e\ge2g$.

\subsection{Normalization of the family}
Put
\[
 B=L(-mp_0),\qquad f=[-m]:J\longrightarrow J,\qquad V=f^*W_B .
\]
Here $[b]$ denotes multiplication by the integer $b$. In
\eqref{eq:jets} we have $d-m=r+g-1\ge2g-1$.

\begin{lemma}\label{lem:identify}
Up to tensoring with a constant one-dimensional vector space,
\begin{equation}\label{eq:restrict}
          R^k(L)\simeq j^*V\otimes\OO_C(-mp_0).
\end{equation}
Moreover $\rk V=r$, $c_1(V)=-m^2\theta$ and $\ch_2(V)=0$.
\end{lemma}

\begin{proof}
Let $p_1,p_2:C\times C\to C$ be the projections and $\Delta$
the diagonal. By the definition
$P^k(L)=p_{2*}(p_1^*L\otimes\OO_{m\Delta})$,
\[
             R^k(L)=p_{2*}\bigl(p_1^*L(-m\Delta)\bigr).
\]
The fiber of the family on the right over $x$ is
$L(-mx)=B\otimes\OO_C(mp_0-mx)$, and its restriction to
$\{p_0\}\times C$ is $L|_{p_0}\otimes\OO_C(-mp_0)$.
Hence, up to a constant factor, the family equals
\[
    p_1^*B\otimes(\id_C\times(f\circ j))^*\PP
                 \otimes p_2^*\OO_C(-mp_0).
\]
Cohomology and base change and the projection formula now give
\eqref{eq:restrict}. The numerical assertions follow from
\eqref{eq:pic} and $f^*\theta=m^2\theta$.
\end{proof}

\subsection{Stability after the isogeny}
The finite \'etale map $f$ preserves semistability on pullback.
Indeed, the maximal destabilizing subsheaf would be invariant under
the deck group and descend to a destabilizing subsheaf, since
$f^*\theta$ is proportional to $\theta$. For the strict assertion
we must exclude isomorphisms between distinct character twists.

\begin{lemma}\label{lem:twists}
If $r+1>2g-2$, then $W_B\otimes\eta\not\simeq W_B$ for every
nontrivial $\eta\in\Pic^0(J)$.
\end{lemma}

\begin{proof}
Set $D=B(p_0)$ and $M_D=R^0(D)$. By \cref{lem:identify} with
$m=1$ and $L$ replaced by $D$, we have
$(-j)^*W_B\simeq M_D(p_0)$. Autoduality of the Jacobian
\cite[\S6]{Mil} implies that $\alpha=(-j)^*\eta$ is nontrivial.
An isomorphism $W_B\otimes\eta\simeq W_B$ would imply
$M_D^\vee\otimes\alpha\simeq M_D^\vee$.

The dual evaluation sequence and $H^0(D^{-1})=0$ give
$h^0(M_D^\vee)\ge h^0(D)=r+1$. On the other hand, set
$T=\omega_C\otimes\alpha^{-1}$. Since $h^1(T)=0$ and $h^0(T)=g-1>0$,
Serre duality and the evaluation sequence give
\begin{align*}
 h^0(M_D^\vee\otimes\alpha)
 &=h^1(M_D\otimes T)\\
 &=\dim\coker\bigl(H^0(D)\otimes H^0(T)\longrightarrow H^0(D\otimes T)\bigr)\\
 &\le h^0(D\otimes T)-h^0(D)=2g-2 .
\end{align*}
For the inequality, multiplication by any nonzero section of $T$
is injective on $H^0(D)$. The two estimates are incompatible.
\end{proof}

\begin{proposition}\label{prop:pull}
If $r+1>2g-2$, then $V$ is $\theta$-stable.
\end{proposition}

\begin{proof}
The character decomposition for the isogeny and the projection
formula give
\[
 f_*\OO_J=\bigoplus_{\eta\in\Pic^0(J)[m]}\eta,\qquad
 f_*V=\bigoplus_{\eta\in\Pic^0(J)[m]} W_B\otimes\eta .
\]
The second sum consists of pairwise nonisomorphic stable bundles
of the same slope by \cref{lem:twists}. Suppose that
$U\subset V$ has smaller positive rank and the same slope.
As the tangent bundle of $J$ is trivial, Grothendieck--Riemann--Roch
gives $c_1(f_*U)=f_*c_1(U)$. Since $\deg f=m^{2g}$, we obtain
\[
              \mu_\theta(f_*U)=m^{-2}\mu_\theta(U).
\]
Thus $f_*U$ has the slope of $f_*V$ and is semistable.

Choose a subsheaf $Z\subseteq f_*U$ of that slope and of minimal
positive rank. It is stable. A nonzero projection of $Z$ to a
summand of $f_*V$ is injective and has full rank in the summand,
by stability on both sides. The cokernel has no divisorial support,
since the slopes agree and $\theta$ is ample. Passing to reflexive
hulls identifies $Z^{\vee\vee}$ with that summand. Any other
nonzero projection would identify it with a second summand.
Consequently $f_*U$ contains an entire summand at the generic point.

The inclusion $f_*U\subset f_*V$ is an inclusion of $f_*\OO_J$-modules.
Multiplication between character lines gives isomorphisms
$\eta\otimes\eta'\to\eta\eta'$, as can be checked on a trivialization
of the torsor. Thus containing one generic summand forces $f_*U$
to contain them all. This contradicts the rank of $U$.
\end{proof}

\section{The flag of symmetric products}\label{sec:sym}

For $n\ge1$ write $S_n=C^{(n)}$ and $S_0=\operatorname{Spec}\kfield$,
where $\kfield$ is the base field. Let
\[
  i_n:S_{n-1}\longrightarrow S_n,\quad D\longmapsto D+p_0,
  \qquad a_n:S_n\longrightarrow J,\quad D\longmapsto\OO_C(D-np_0).
\]
Set $x_n=i_n(S_{n-1})$, viewed both as a divisor and as a numerical
class. We recall the identities
\begin{equation}\label{eq:flag}
 x_n^n=1,\qquad i_n^*x_n\equiv x_{n-1},\qquad
 a_n i_n=a_{n-1},\qquad (a_n)_*x_n^{n-1}=[j(C)]
\end{equation}
with the middle two for $n\ge2$.
Indeed, the pullback of $x_n$ under $C^n\to S_n$ is the sum of
the point divisors in the $n$ factors. This sum is ample and has
top intersection $n!$, so $x_n$ is ample of degree one. Moving
$p_0$ to a different point in the definition of the divisor gives
an algebraically equivalent divisor whose restriction to the fixed
$S_{n-1}$ is the corresponding point divisor there. Iteration and
the projection formula give the last identity. See also
\cite[Chapter~VII]{ACGH} and \cite[Fact~2.1 and Lemma~2.2]{BKLV}.

\begin{proposition}\label{prop:top}
Let $U$ be a $\theta$-semistable vector bundle on $J$ and put $N=2g$.
Then $a_N^*U$ is $x_N$-semistable. If $U$ is stable, so is $a_N^*U$.
\end{proposition}

\begin{proof}
Write $W=W_{\OO_C(Np_0)}$, a stable bundle of rank $g+1$.
The map $\pi=a_N$ identifies $S_N$ with the projective bundle
of lines in the fibers of $W$. In this convention
\[
 \OO_{S_N}(x_N)\simeq\OO_{\pP(W)}(1),\qquad
 \pi_*\OO_{S_N}(\ell x_N)=\Sym^\ell W^\vee\quad(\ell\ge0).
\]
Indeed $x_N$ is the zero divisor of the evaluation at $p_0$ on
the tautological line. The target is constant by normalization,
and evaluation is surjective on each space of sections since
$N-1>2g-2$.

Let $T\subset\pi^*U$ be saturated of rank $0<b<\rk U$. Write
$\det T=\pi^*D\otimes\OO_{S_N}(-\ell x_N)$ for $D\in\Pic(J)$.
Taking exterior powers and double duals gives a nonzero map
$\det T\to\pi^*(\bigwedge^b U)$. Restricting to the generic
projective fiber shows that $\ell\ge0$. Adjunction yields
\[
          D\longrightarrow\bigwedge^b U\otimes\Sym^\ell W^\vee
\]
with nonzero image. The target is $\theta$-semistable by the
characteristic-zero tensor product theorem
\cite[Theorem~3.1.4 and Corollary~3.2.10]{HL}.
By \eqref{eq:class} and \eqref{eq:pic},
$\mu_j(W^\vee)=g/(g+1)$. Using \eqref{eq:flag} we find
\begin{equation}\label{eq:det}
 \begin{aligned}
 c_1(T)\cdot x_N^{N-1}
 &=c_1(D)\cdot[j(C)]-\ell\\
 &\le b\mu_j(U)+\ell\,\frac{g}{g+1}-\ell\\
 &=b\mu_{x_N}(\pi^*U)-\frac{\ell}{g+1}.
 \end{aligned}
\end{equation}
This proves semistability and shows why $N=2g$ is useful.

In case of equal slopes we have $\ell=0$. The generic line
defined by $D\to\bigwedge^b U$ becomes a Pl\"ucker line after
extending scalars from $\kfield(J)$ to $\kfield(S_N)$.
Since the Pl\"ucker equations already vanish over $\kfield(J)$,
the line defines a $b$-plane over $\kfield(J)$. Let $T_0\subset U$
be the saturated subsheaf with this generic fiber. The quotient
$\pi^*(U/T_0)$ is torsion-free, as one sees on the affine-space
charts of the projective bundle by flat pullback of a local embedding
into a free sheaf. Hence $\pi^*T_0$ and $T$ are both saturated in
$\pi^*U$ and agree at the generic point. They are equal. By
\eqref{eq:flag} this gives $\mu_j(T_0)=\mu_j(U)$, impossible when
$U$ is stable.
\end{proof}

\begin{proof}[Proof of \cref{thm:main}]
Take $E_n=a_n^*V$. The rank bound implies $r+1>2g-2$, so
\cref{prop:pull,prop:top} give stability of $E_{2g}$. For $n\ge2$
we have $i_n^*E_n=E_{n-1}$ and
\[
 \rk E_n=r,\qquad c_1(E_n)\cdot x_n^{n-1}=-gm^2=-A,\qquad
             2\ch_2(E_n)\cdot x_n^{n-2}=0 .
\]
These follow from \cref{lem:identify} and \eqref{eq:flag}. Apply
\cref{thm:rest} successively with $X=S_n$, $H=Y=x_n$,
for $n=2g,2g-1,\ldots,2$. At each step the induced polarization
is numerically $x_{n-1}$. Thus $E_1=j^*V$ is stable.
The twist in \eqref{eq:restrict} preserves stability.
\end{proof}

\begin{remark}
For semistability alone one may omit \cref{lem:twists,prop:pull}
and the equality argument in \cref{prop:top}. Descent of the first
Harder--Narasimhan term suffices for the starting semistability of $V$.
\end{remark}

\section{The theta divisor in genus two}\label{sec:surface}

We now prove \cref{thm:two}. This section uses \cref{lem:identify}
and the semistability of $V$ under isogeny pullback, independently of
the restriction theorem in \cref{sec:restr}. We may work over $\CC$.
Indeed, the data of a counterexample, including a subbundle and
its locally free quotient, descend to a finitely generated extension
of $\QQ$. An embedding of this field in $\CC$ preserves the ranks
and degrees in question.

Let $X=J$ and $H=j(C)$. This is a theta divisor with $H^2=2$.
Put $a=m^2$ and assume first that $r>2a$. We identify $X$ with
$\widehat X$ by
\[
 \lambda_H(y)=t_y^*\OO_X(H)\otimes\OO_X(-H),\qquad t_y(x)=x+y .
\]
With this convention $j^*\lambda_H=-\id_J$. For completeness, if
$\iota$ is the hyperelliptic involution and $y\in C$ is general,
then $j^*t_{j(y)}^*H=p_0+\iota(y)$. Indeed the condition is that
$x+y\sim p_0+z'$ for some $z'\in C$. Either the two divisors agree
or both lie in the canonical pencil. The two resulting points are
distinct for general $y$, and the intersection number is two.
Adjunction gives $j^*\OO_X(H)\simeq\omega_C$, so the pullback of
$\lambda_H(j(y))$ is $\OO_C(p_0-y)$. The Abel curve generates $J$.

Let $\Phi$ be the Fourier--Mukai autoequivalence of $D^b(X)$ defined
by the normalized Poincar\'e bundle under this identification
\cite{Muk}. Set $P=j_*B$ and $T=[m]_*P$. One has
\begin{equation}\label{eq:transform}
 \begin{gathered}
 \ch(P)=(0,H,r),\qquad \ch(T)=(0,aH,r),\\
 \Phi(T)\simeq V,\qquad \ch(V)=(r,-aH,0).
 \end{gathered}
\end{equation}
The first line uses $\chi(B)=r$, the trivial Todd class of $X$, and
$[m]_*H=aH$ numerically. For the second, pull the Poincar\'e kernel
back by $([m]\circ j)\times\id_X$. Its restriction over $y\in X$
represents $j^*[m]^*\lambda_H(y)=[-m]y$, and it is normalized along
$\{p_0\}\times X$. Thus the transform is the direct image of the
family defining $[-m]^*W_B$. All higher direct images vanish since
$\deg B=r+1>2$.

\subsection{The stability conditions}
We specify the normalizations used in the proof. Put
$\mu(F)=Hc_1(F)/(2\rk F)$ for positive-rank sheaves on $X$.
For $z=b+\ii t$ with $t>0$ let $\sigma_z$ be the geometric stability
condition with central charge
\begin{equation}\label{eq:central}
 Z_z(F)=\langle \exp(zH),\ch(F)\rangle
       =-\ch_2(F)+zHc_1(F)-z^2\rk F
\end{equation}
and heart $\Coh^b(X)=\langle\mathcal F_b[1],\mathcal T_b\rangle$.
Here $\mathcal F_b$ consists of torsion-free sheaves with maximal
slope at most $b$, and $\mathcal T_b$ consists of sheaves whose
torsion-free part is zero or has minimal slope greater than $b$.
See \cite[\S\S6,7,15]{Bri} and \cite{MYY}.

Write $\ch^b(F)=\exp(-bH)\ch(F)$ and
$\delta_b(F)=H\ch_1^b(F)/2$. The imaginary part of $Z_z(F)$ is
$2t\delta_b(F)$, nonnegative in this heart. For $\delta_b(F)>0$,
phase is strictly increasing as a function of
\begin{equation}\label{eq:nutilt}
         \nu_z(F)=\frac{\ch_2^b(F)-t^2\rk F}{\delta_b(F)} .
\end{equation}

\begin{lemma}\label{lem:rotation}
If $F$ is $\sigma_{-1/z}$-stable, then $\Phi(F)$ is
$\sigma_z$-stable, up to the change of phase. If $F$ is
$\sigma_{z+1}$-stable, then $F(-H)$ is $\sigma_z$-stable.
\end{lemma}

\begin{proof}
On the cohomological Mukai lattice the transform exchanges $1$ and
the point class and carries $H$ to $-H$. The first two identities
follow from the transforms of $\OO_X$ and a skyscraper sheaf.
For the last one, the transform of $\OO_X(H)$ has Chern character
$\exp(-H)$ by the theorem of the square and $h^0(\OO_X(H))=1$.
For $w\ne0$ we get
$\Phi^H(\exp(wH))=w^2\exp(-H/w)$. The Mukai isometry gives
\[
     Z_z(\Phi F)=z^2 Z_{-1/z}(F),\qquad Z_z(F(-H))=Z_{z+1}(F).
\]
The first equality holds on the full numerical lattice, since it
only requires the transform of the vector defining the functional.

By \cite[Theorem~15.2 and the paragraph following it]{Bri},
autoequivalences preserve the distinguished component of the
stability manifold of an abelian surface. The central-charge map
on this component is a universal covering with deck group generated
by the shift $[2]$. After a lifted rotation and dilation by the
nonzero scalar $z^2$, the transported condition and $\sigma_z$
have the same central charge. Their remaining difference is an
even shift. These operations relabel the phases without changing
the collection of stable objects. The tensor assertion follows
in the same way, or directly by identifying the two tilted hearts.
\end{proof}

\subsection{Stability on two vertical lines}

\begin{lemma}\label{lem:translate}
Every translate of $P$ is $\sigma_z$-stable when $b=\Re z=\pm a$
and $t>0$.
\end{lemma}

\begin{proof}
Translation preserves the heart and the central charge, so we treat
$P$. We have $\delta_b(P)=1$ and $\nu_z(P)=r-2b\ge1$. Let
$0\ne U\subsetneq P$ be a subobject in $\Coh^b(X)$. Taking
ordinary cohomology sheaves of the corresponding triangle shows
that $U$ is a sheaf in $\mathcal T_b$ and that the kernel of the
map of sheaves $U\to P$ lies in $\mathcal F_b$.

The torsion subsheaf of $U$ therefore injects into $P$. If nonzero,
it has $\delta_b=1$ since $P$ is pure of generic rank one on the
integral curve $H$. We have $\delta_b(U)\le1$, and any nonzero
torsion-free part of $U$ would contribute strictly positively.
It follows that $U$ injects into $P$ as a sheaf, with nonzero
finite-length cokernel. Thus $\nu_z(U)<\nu_z(P)$.

If $U$ is torsion-free, write $u_i$ and $b+x_i$ for the ranks and
slopes of its ordinary Harder--Narasimhan factors. We have
$x_i>0$ and $\sum_i u_ix_i=\delta_b(U)\le1$. Bogomolov's inequality
and the Hodge index theorem with $H^2=2$ give
\[
 \ch_2^b(U)\le\sum_i u_ix_i^2\le\sum_i u_ix_i=\delta_b(U).
\]
Indeed the corresponding untwisted bound on the $i$-th factor
is $u_i(b+x_i)^2$, and $x_i\le1$. Hence
$\nu_z(U)<1\le\nu_z(P)$ since $t>0$. In both cases $\delta_b(U)>0$,
so these comparisons prove stability.
\end{proof}

\begin{lemma}\label{lem:desc}
The sheaf $T$ is $\sigma_w$-stable if $\Re w=1$ or $\Re w=-1$.
\end{lemma}

\begin{proof}
For $\beta=\Re w$, pullback by $[m]$ induces an exact faithful
functor $\Coh^\beta(X)\to\Coh^{a\beta}(X)$. Indeed the
isogeny is finite \'etale, preserves ordinary semistability by
descent, and multiplies ordinary slopes by $a$. Thus it takes
the two halves of the defining torsion pair into the corresponding
halves. Faithfulness also follows from the trace splitting.
We have
\[
 Z_{aw}([m]^*F)=a^2 Z_w(F),\qquad
 [m]^*T=\bigoplus_{\tau\in X[m]}t_\tau^*P .
\]
By \cref{lem:translate} this is a sum of stable objects of the same
phase. A subobject of larger phase downstairs would pull back to
one of larger phase upstairs, so $T$ is semistable.

The translated supports are distinct, since a translation preserving
$H$ belongs to the kernel of the principal polarization. In the
abelian category of semistable objects of this phase the summands
are therefore pairwise nonisomorphic simple objects. A subobject
of the same phase pulls back to the sum of a subset of the summands.
The pullback has its natural descent datum, while $X[m]$ acts
transitively on the summands. The subset is either empty or the
whole set. Faithful exactness excludes a nonzero proper subobject
of the same phase downstairs.
\end{proof}

\par\penalty-150\relax
\subsection{Restriction at equal phase}
We choose the central charge so that the restriction triangle has
outer terms of the same phase. The two vertical lines of
\cref{lem:desc} are precisely the inverse images needed for this
choice.
\begin{proof}[Proof of \cref{thm:two}]
Assume $r>2a$ and put $v=a/r$. The choice
\begin{equation}\label{eq:special}
 z=-\tfrac12-v+\ii t,\qquad t=\sqrt{\tfrac14-v^2}
\end{equation}
gives $|z|^2=\tfrac12+v$ and $|z+1|^2=\tfrac12-v$. In particular
$\Re(-1/z)=1$ and $\Re(-1/(z+1))=-1$. Applying
\cref{lem:desc,lem:rotation} to \eqref{eq:transform} shows that
$V$ and $V(-H)[1]$ are $\sigma_z$-stable.
They both belong to the heart, since $V$ is slope semistable and
\[
             \mu(V(-H))=-v-1<\Re z<-v=\mu(V).
\]
Using \eqref{eq:central} we obtain
\[
 Z_z(V)=-rz(z+2v)=\ii rt,\qquad
 Z_z(V(-H)[1])=r(z+1)(z+1+2v)=\ii rt .
\]

We spell out the equal-phase argument of
\cite[Proposition~4.2 and Corollary~4.3]{Fey} in this setting.
The restriction triangle gives an exact sequence in the heart
\begin{equation}\label{eq:heart}
 0\longrightarrow V\longrightarrow j_*(V|_H)
     \longrightarrow V(-H)[1]\longrightarrow0 .
\end{equation}
The middle object is semistable of phase $1/2$. Any saturated
subbundle $F\subset V|_H$ of smaller positive rank gives a
subobject $j_*F$ in the heart, since its quotient is a torsion
sheaf on $X$. As $\ch_2(j_*F)=\chi(F)=\deg F-\rk F$, one has
\[
          \nu_z(j_*F)=\mu_C(F)-1-2\Re z .
\]
Consequently $\mu_C(F)\le\mu_C(V|_H)$. Equality would give a
nonzero proper subobject in the abelian category of phase $1/2$.
By \eqref{eq:heart} the middle object has length two there, with
simple factors of ranks $r$ and $-r$ on $X$. Such a subobject has
length one, whereas $j_*F$ has rank zero. This proves stability,
and \eqref{eq:restrict} gives the desired conclusion.

If $r=2a$ and $m\ge2$, the degree is $2m^2+k+2\ge 2g+1$,
so that $L$ is very ample and \cite[Corollary~1.4]{EN} applies.
For $m=1$ the endpoint is $d=4$, where
\cite[Proposition~3.2]{EL} applies without a very ampleness
hypothesis.
\end{proof}

\begin{remark}
No Picard number assumption enters the proof. The calculation in
\cref{lem:rotation} uses only the three classes $1,H,[\mathrm{pt}]$,
and the estimate in \cref{lem:translate} uses the Hodge index theorem
for arbitrary first Chern classes. At $r=2a$ the height in
\eqref{eq:special} vanishes, explaining the separate treatment of
the endpoint.
\end{remark}

\section{Auxiliary bundles at ranks divisible by \texorpdfstring{$A$}{A}}\label{sec:test}

In this section $g\ge2$ and $r=\ell A$ with $\ell\ge1$. Put
$R=R^k(L)$ and $b=g-1+m$. Our starting point is the elementary
direction of the cohomological criterion for semistability
\cite{Fal,Pop}. If a bundle $U$ of positive rank satisfies
\[
             \chi(R\otimes U)=0,\qquad H^0(R\otimes U)=0,
\]
then $R$ is semistable. Indeed, if $\mu(S)>\mu(R)$ for a subbundle
$S\subset R$, then $\chi(S\otimes U)>0$, a contradiction.
Since $\mu(R)=-m-1/\ell$, the required slope of $U$ is $b+1/\ell$.
We will take $U$ of rank $\ell$ and degree $\ell b+1$.

\subsection{A kernel of rank one}
For a vector bundle $U$ write $R^k(U)$ for the kernel of its
evaluation map to $P^k(U)$. Interchanging the projections on
$C\times C$ gives
\begin{equation}\label{eq:switch}
 \begin{aligned}
 H^0(C,R\otimes U)
 &\simeq H^0(C\times C,p_1^*L\otimes p_2^*U(-m\Delta))\\
 &\simeq H^0(C,L\otimes R^k(U)).
 \end{aligned}
\end{equation}
This is the symmetry underlying \cite[Proposition~2.7 and the
proof of Theorem~1.2]{EN}. Suppose now that $U$ has rank $\ell$
and degree $\ell b+1$, and that $H^1(U(-mx))=0$ for every
$x\in C$. Then $H^1(U)=0$, $h^0(U)=\ell m+1$, and evaluation
of $k$-jets is everywhere surjective. Its kernel is a line
bundle, and the filtration of principal parts gives, up to a
constant line,
\begin{equation}\label{eq:rankone}
 L\otimes R^k(U)\simeq
 L\otimes(\det U)^{-m}\otimes\omega_C^{-\ell m(m-1)/2}.
\end{equation}
The degree is $d-m(\ell b+1)-\ell m(m-1)(g-1)=g-1$.
Thus it is enough to arrange that this bundle lies outside the
theta divisor in $\Pic^{g-1}(C)$.

For $F\in\Pic^b(C)$ let
\[
             B_F=\{x\in C\mid h^0(F(-mx))>0\}.
\]
The fibers $F(-mx)$ have Euler characteristic zero. We record
precisely how their exceptional points vary.

\begin{lemma}\label{lem:exceptional}
For general $F$, the set $B_F$ consists of $A$ distinct points,
each with $h^0(F(-mx))=h^1(F(-mx))=1$. Over a dense open subset
of $\Pic^b(C)$ the incidence variety of pairs $(F,x)$ with
$x\in B_F$ is an irreducible finite \'etale cover of degree $A$.
One may require $B_F$ to avoid any fixed finite subset of $C$.
\end{lemma}

\begin{proof}
Let $\Theta\subset\Pic^{g-1}(C)$ be the effective theta divisor.
The incidence is isomorphic to $C\times\Theta$ via
$(x,M)\mapsto(M(mx),x)$. It is integral of dimension $g$.
For fixed $F$ the map $x\mapsto F(-mx)$ pulls back the theta
class to degree $gm^2=A$, by \eqref{eq:class}. For general $F$
the image is not contained in $\Theta$, since one may require
$F(-mp_0)$ to be noneffective. The projection is therefore
dominant and generically finite of degree $A$. It is finite
\'etale over a dense open set by characteristic zero and properness.
The subset of $\Theta$ on which $h^0\ge2$ has dimension at most
$g-2$, by the fibers of $C^{(g-1)}\to\Theta$. Its contribution
can be removed from the base. Each prescribed point to be avoided
excludes only one translate of $\Theta$.
\end{proof}

Choose $\ell-1$ general line bundles $F_i$ of degree $b$, with
the sets $B_{F_i}$ pairwise disjoint. Choose also a general line
bundle $G$ of degree $b+1$. We can require
\begin{equation}\label{eq:G}
         h^1(G(-mx))=0,\qquad h^0(G(-mx))=1\qquad(x\in C).
\end{equation}
Indeed the exceptional $G$ are of the form $\omega_C(mx-D)$
with $D$ effective of degree $g-2$, a locus of dimension at most
$g-1$. We also require
\begin{equation}\label{eq:avoid}
    L\otimes\bigl(G\otimes\textstyle\bigotimes_i F_i\bigr)^{-m}
       \otimes\omega_C^{-\ell m(m-1)/2}\notin\Theta .
\end{equation}
For fixed $F_i$ this holds on a dense open set of $G$, since
multiplication by $-m$ on $J$ is surjective.

Consider the extensions
\begin{equation}\label{eq:ext}
 0\longrightarrow\bigoplus_{i=1}^{\ell-1}F_i
 \longrightarrow U_e\longrightarrow G\longrightarrow0,\qquad
 e=(e_i)\in\bigoplus_i\Ext^1(G,F_i).
\end{equation}
For $x\in B_{F_i}$ the boundary map after twisting by $-mx$ has
only one possibly nonzero component,
\[
          H^0(G(-mx))\longrightarrow H^1(F_i(-mx)).
\]
Both spaces are one-dimensional. The map is a nonzero linear
functional $\lambda_{i,x}$ of $e_i$, up to a scalar. Indeed, its
Serre dual description is the product of nonzero sections under
\begin{equation}\label{eq:lambda}
 H^0(G(-mx))\otimes H^0(\omega_C F_i^{-1}(mx))
               \longrightarrow H^0(\omega_C G F_i^{-1})
               =\Ext^1(G,F_i)^\vee .
\end{equation}
It follows that $H^1(U_e(-mx))=0$ for all $x$ as soon as each
$\lambda_{i,x}(e_i)\ne0$. This excludes only finitely many
hyperplanes. Equations \eqref{eq:switch}--\eqref{eq:rankone}
and \eqref{eq:avoid} show that
\begin{equation}\label{eq:acyclic}
  H^0(R\otimes U_e)=H^1(R\otimes U_e)=0
     \quad\text{whenever all }\lambda_{i,x}(e_i)\ne0 .
\end{equation}
This proves the semistability assertion of \cref{thm:progression}.
For $\ell=1$ the construction simply takes $U=G$.

\subsection{The hyperplanes are distinct}
Assume now that $\ell\ge2$. We shall vary $F=F_1$ and the first
extension class, keeping the remaining data fixed. We first
separate the linear factors that can occur in the determinant.

\begin{lemma}\label{lem:distinct}
For a general pair $(F,G)$ as above the $A$ linear forms in
\eqref{eq:lambda} for $x\in B_F$ are pairwise nonproportional.
\end{lemma}

\begin{proof}
There are only finitely many pairs $x\ne y$ with
$\OO_C(m(x-y))\simeq\OO_C$. Indeed $j(x)-j(y)$ is a nonzero
$m$-torsion point, and $j(C)$ meets each such translate in a
finite set. If the two curves coincided, translation by this
point in the first summand of the $(g-1)$-fold sum of $j(C)$
would preserve a theta divisor. This is impossible for a
principal polarization. By \cref{lem:exceptional} we may exclude
all these points from $B_F$.

Fix such an $F$. For $x\in B_F$ write $D_x$ for the divisor of
the unique section up to scalar of $\omega_C F^{-1}(mx)$.
The $D_x$ are pairwise distinct by the preceding paragraph.
Let $E_x$ be the divisor of the section of $G(-mx)$.
For general $G$ every $E_x$ avoids the union of the supports of
all $D_y$, since each condition $h^0(G(-mx-p))>0$ for a fixed
$x,p$ excludes a theta translate. The zero divisor of the
product in \eqref{eq:lambda} is $D_x+E_x$. Restricting its
support with multiplicities to the union of the supports of
the $D_y$ recovers $D_x$. The products are therefore distinct
up to scalars.

This property is open in the pair $(F,G)$. Over the open set
of \cref{lem:exceptional}, the marked points form a finite
\'etale cover, and the two spaces on the left of
\eqref{eq:lambda} form line bundles by base change. Proportionality
is closed on the finite cover marking two distinct points, and
hence has closed image on the base.
\end{proof}

\subsection{A boundary determinant}
\begin{proof}[Proof of the stability assertion in \cref{thm:progression}]
Suppose that $S\subset R$ is a proper subbundle of smaller positive
rank and $\mu(S)=\mu(R)$. Since the reduced denominator of the
slope is $\ell$, write $\rk S=\ell t$ with $0<t<A$.
Choose general $G,F_2,\ldots,F_{\ell-1}$ and fix $e_i$ for $i\ge2$
outside the corresponding hyperplanes. We may vary $F_1=F$ over
a nonempty open subset $\mathcal B\subset\Pic^b(C)$ on which all
the preceding conditions hold. Indeed they hold on a dense open
subset of the product of the parameter spaces, by
\cref{lem:exceptional,lem:distinct} and \eqref{eq:avoid}.

For each $F\in\mathcal B$ there exists $e_1$ satisfying
\eqref{eq:acyclic}. Since $\chi(S\otimes U_e)=0$ and
$S\otimes U_e$ injects into $R\otimes U_e$, both cohomology
groups of $S\otimes U_e$ vanish for such an $e_1$. The sequence
\eqref{eq:ext} then gives
\[
 H^0(S\otimes F_i)=0,\quad h^1(S\otimes F_i)=t,\qquad
 H^1(S\otimes G)=0,\quad h^0(S\otimes G)=(\ell-1)t .
\]
The dimensions follow from Riemann--Roch. Consider the determinant
of the boundary map
\begin{equation}\label{eq:boundary}
 H^0(S\otimes G)\xrightarrow{\ \partial_e\ }
              \bigoplus_{i=1}^{\ell-1} H^1(S\otimes F_i).
\end{equation}
After choices of bases this is a nonzero polynomial $P_F$ in
$e_1\in\Ext^1(G,F)$. The first $t$ rows are linear in $e_1$ and
all other rows are fixed, so $P_F$ is homogeneous of degree $t$.

By \eqref{eq:acyclic} every zero of $P_F$ lies on one of the
hyperplanes $\lambda_{1,x}=0$. Since $t>0$, the Nullstellensatz and unique factorization
over an algebraically closed field implies that at least one of
the forms $\lambda_{1,x}$ divides $P_F$. We show that all of
them must divide it.

Let $\mathcal I\to\mathcal B$ be the irreducible finite \'etale
cover of \cref{lem:exceptional}. On $\mathcal I$ the condition
\[
              P_F|_{\ker\lambda_{1,x}}=0
\]
is closed. To see this, use a Poincar\'e bundle for the varying
$F$. The spaces $\Ext^1(G,F)$ form a vector bundle on $\mathcal B$
since $\deg(FG^{-1})=-1$. The cohomology groups in
\eqref{eq:boundary} have constant dimensions and the boundary
maps are relative cup products. Thus the determinant is a
homogeneous form with coefficients in a line bundle, and
\eqref{eq:lambda} defines a hyperplane subbundle after pullback
to $\mathcal I$. Vanishing of every coefficient of the restricted
form is a closed condition.

This closed locus maps onto $\mathcal B$ by the factorization
just proved. Since $\mathcal I$ is irreducible and finite over
$\mathcal B$, the locus is all of $\mathcal I$. For each general
$F$ the $A$ distinct linear forms of \cref{lem:distinct} therefore
divide $P_F$. This contradicts $\deg P_F=t<A$ and proves stability.
\end{proof}

\end{document}